\documentclass[11pt,reqno,a4paper]{amsart}

\usepackage[a4paper,margin=25mm]{geometry}
\usepackage{amsmath,amssymb,amsthm,mathtools}
\usepackage{enumitem,mathrsfs}
\usepackage{hyperref}

\usepackage{tikz}
\usetikzlibrary{arrows.meta,calc,patterns,decorations.pathreplacing}

\usepackage{tcolorbox}
\newtcolorbox{roadstep}[2]{
  colback=white,colframe=black!30,colbacktitle=black!5,coltitle=black,
  boxrule=0.4pt,arc=1mm,left=7pt,right=7pt,top=6pt,bottom=6pt,
  toptitle=4pt,bottomtitle=4pt,before skip=5pt,after skip=5pt,
  fonttitle=\normalsize\sffamily\bfseries,
  title={Step~#1: #2}}

\definecolor{GuideInk}{HTML}{1F2937}
\definecolor{GuideMuted}{HTML}{566170}
\definecolor{GuideBlue}{HTML}{1E568C}
\definecolor{GuideRed}{HTML}{AD4E32}
\definecolor{GuideGreen}{HTML}{237454}
\definecolor{GuideGreenDark}{HTML}{16533B}
\definecolor{GuideTint}{HTML}{E0F0E5}
\definecolor{GuidePale}{HTML}{F7F8FA}

\newtheorem{theorem}{Theorem}[section]

\newtheorem{corollary}[theorem]{Corollary}
\newtheorem{lemma}[theorem]{Lemma}

\newtheorem{conjecture}[theorem]{Conjecture}
\newtheorem{claim}[theorem]{Claim}
\newtheorem{definition}[theorem]{Definition}

\theoremstyle{remark}
\newtheorem{rmk}[theorem]{Remark}

\numberwithin{equation}{section}

\newcommand{\R}{\mathbb R}

\newcommand{\supp}{\operatorname{supp}}

\newcommand{\Id}{\mathrm{Id}}

\newcommand{\E}{\mathcal{E}}

\newcommand{\HH}{\mathcal{H}}

\newcommand{\Z}{\mathbb{Z}}

\newcommand{\ind}{\mathbf{1}}

\DeclareMathOperator{\re}{Re}
\newcommand{\LL}{\mathcal L}

\title[An elementary proof of sharp $\ell^{2}$ decoupling for the paraboloid in $\mathbb{R}^{3}$]{An elementary proof of sharp $\ell^{2}$ decoupling for the paraboloid in $\mathbb{R}^{3}$}

\author[Oliveira]{Itamar Oliveira}
\address[Itamar Oliveira]{School of Mathematics, The Watson Building, University of Birmingham, Edgbaston, Birmingham, B15 2TT, England.}
\email{i.oliveira@bham.ac.uk, oliveira.itamar.w@gmail.com}

\author[Ramos]{Javier Ramos}
\address[Javier Ramos]{Universidad Aut\'onoma de Madrid, 28049, Spain}
\email{j.ramos@uam.es}



\begin{document}

\begin{abstract} We present a simple proof of the sharp $\ell^{2}$ decoupling inequality for the paraboloid in $\mathbb{R}^{3}$. The argument requires very little beyond basic calculus and linear algebra.

\end{abstract}

\maketitle

    \setcounter{tocdepth}{1}
    \tableofcontents
    \setcounter{tocdepth}{2}

\section{Introduction}

\subsection*{Background} Over the past decade, Bourgain and Demeter's breakthrough
on $\ell^2$ decoupling \cite{BD} has had far-reaching
consequences in harmonic analysis, number theory and
PDEs, including sharp Strichartz estimates and the
resolution of Vinogradov's mean value conjecture
\cite{BDG}. 

Originating in Wolff's work on local
smoothing \cite{Wolff}, decoupling inequalities are commonly proved via multiscale wave packet analysis combined with
multilinear restriction theory and
induction on scales. The `self-referential shape' of the inequality \eqref{dec-ineq} (the same object appears on both sides at different scales) makes these techniques particularly natural for approaching the problem. The reader is referred to Demeter's book
\cite{Demeter} for a proper introduction to the subject.

For $R\geq 1$, let $\mathcal{N}_{R^{-1}}(\mathbb{P}^{d-1})$ denote the $R^{-1}$-neighbourhood of the truncated paraboloid $\xi\mapsto q(\xi)=\frac{|\xi|^{2}}{2}$:
\begin{equation*}
    \mathbb{P}^{d-1}:=\{(\xi,q(\xi)):|\xi|\leq 1,\xi\in\mathbb{R}^{d-1}\}\subset\mathbb{R}^{d}.
\end{equation*}
Let $\Theta:=\{\theta\}$ be a tiling of $\mathcal{N}_{R^{-1}}(\mathbb{P}^{d-1})$ by $R^{-1/2}\times \cdots \times R^{-1/2}\times R^{-1}$ approximately rectangular boxes $\theta$ with bounded overlap, and assume that their centres $\xi_\theta$ are distinct points of $R^{-1/2}\mathbb{Z}^{d-1}$. Define $f_{\theta}=(\widehat{f}\chi_{\theta})^{\vee}$. This way, for some fixed $C_0>0$ we have 
\begin{equation}\label{cap}
 \supp\widehat f_\theta\subset
 \{(\xi,\tau):|\xi-\xi_\theta|\le C_0 R^{-1/2},\
                 |\tau-q(\xi)|\le C_0 R^{-1}\},\qquad
 |\xi_\theta|\le C_0 .
\end{equation}
Since the centres are distinct points of
$R^{-1/2}\Z^{d-1}$, every ball of radius
$R^{-1/2}$ contains $O_d(1)$ of them. For fixed $x_{0}\in\mathbb{R}^{d}$ and $A>100d$, define $B_R=B(x_0,R)$ and
\[
 w_{B_R}(x)=(1+|x-x_0|/R)^{-A},\qquad
 \|F\|_{L^p(w_{B_R})}^p=\int_{\R^d}|F(x)|^{p}w_{B_R}(x)\,dx .
\]
Let $D_{d,p}(R)$ be the smallest constant such that
\begin{equation}\label{dec-ineq}
    \left\|\sum_{\theta\in\Theta}f_{\theta}\right\|_{L^{p}(B_R)}\leq D_{d,p}(R)\left(\sum_{\theta\in\Theta}\|f_{\theta}\|_{L^{p}(w_{B_{R}})}^{2}\right)^{1/2},
\end{equation}
for any $f\in\mathcal{S}(\mathbb{R}^{d})$ with $\supp{\widehat{f}}\subset\mathcal{N}_{R^{-1}}(\mathbb{P}^{d-1})$. We refer the reader to Chapter 9 of \cite{Demeter} for an in-depth introduction to decoupling theory, as well as to the precise formulation above.

Implicit constants in the decoupling estimates may depend on the fixed parameters $A$ and $C_0$. The following conjecture predicts the optimal behaviour of $D_{d,p}(R)$. We refer the reader to Corollary 13.7 of \cite{Demeter} for the example that gives the matching lower bound at the critical exponent.

\begin{conjecture}[Sharp $\ell^{2}$ decoupling for the paraboloid]\label{main-dec} Let $d\geq 2$ and $p_c(d)=\frac{2(d+1)}{d-1}$. The constant $D_{d,p}(R)$ satisfies
\begin{equation}\label{sharp-decoupling-conjecture}
D_{d,p}(R)\lesssim_{d,p}
\begin{cases}
1,
& 2\le p<p_c(d),\\[2mm]
(\log(1+R))^{1/p_c(d)},
& p=p_c(d),\\[2mm]
R^{\frac{d-1}{4}-\frac{d+1}{2p}},
& p>p_c(d).
\end{cases}
\end{equation}
\end{conjecture}

Bourgain and Demeter \cite{BD} established $D_{d,p}(R)\lesssim_{\varepsilon} R^\varepsilon$ for $2\leq p\leq p_c(d)$ and all $\varepsilon>0$ using multilinear restriction theory and induction on scales. Progress towards removing this loss was made by Guth, Maldague and Wang \cite{GMW}, who proved $D_{2,6}(R)\lesssim (\log(1+R))^{c}$ for some absolute constant $c$ via the
high--low method. In the periodic setting, Herr and Kwak \cite{HK}
used incidence geometry to establish the sharp $(\log(1+N))^{1/4}$ bound for the $L^4$-Strichartz estimate for the Schr\"odinger equation on $\mathbb T^2$, for initial data supported on at most $N$ Fourier modes. Lai and Xu \cite{Lai-Xu} use some of the same main ideas as we do to show that $D_{3,4}(R)\lesssim(\log{(1+R)})^{1/4}$ (see the \textit{Usage of AI declaration} at the end of this section).

In his online talk \cite{Gu22}, Guth designed an axiomatic framework for decoupling by identifying two properties that are sufficient to establish $D_{d,p}(R)\lesssim_{\varepsilon} R^{\varepsilon}$ for the localisations $f_{\theta}$ in the range $2\leq p\leq p_c(d)$: \textit{local constancy} and \textit{local $L^{2}$ orthogonality}. We refer the reader to \cite{CIW} for a detailed description of Guth's approach, which was motivated by the task of understanding the Mizohata-Takeuchi conjecture. These axioms extract the precise information needed to run the Bourgain-Demeter multiscale approach to decoupling.

The goal of this paper is to present an elementary proof of Conjecture \ref{main-dec} for $(d,p)=(3,4)$ that involves very little beyond basic calculus and linear algebra. In fact, we stress that \textit{\textbf{the main result presented here is not the optimal behaviour of $D_{3,4}(R)$}}. This will be a consequence of an abstract entropy inequality under general geometric hypotheses, which is presented in Theorem \ref{mainthm}. Although orthogonality arises naturally in the argument, the proof of the abstract theorem uses no Fourier analysis, makes no reference to any surface, and invokes neither of Guth’s decoupling axioms.

\subsection*{Probability vectors and entropy.} Unless otherwise stated, $\Lambda\subset\mathbb{R}^{2}$ will denote a finite set satisfying the \textit{unit separation condition}
\begin{equation}\label{separationcond}
    |n-m|\geq 1,\quad\forall n,m\in\Lambda,\quad n\neq m.
\end{equation}
A \textit{probability vector} $p=(p_n)_{n\in\Lambda}$ satisfies $p_{n}\geq 0$ for all $n\in\Lambda$ and $\sum_{n\in\Lambda}p_{n}=1$. The \textit{probability simplex} $\Delta_{\#\Lambda}$ is the set of all probability vectors in $\mathbb{R}^{\#\Lambda}$. The \textit{entropy} of a probability vector $p$ is given by

\begin{equation}
    \HH(p)=\sum_{n:p_n>0}p_n\log\frac1{p_n}.
\end{equation}

We will work with special quadruples $(n_{1},n_{2},n_{3},n_{4})\in\Lambda^{4}$ satisfying several conditions collected in the following definition.

\begin{definition} Let $(\Omega,\lambda)$ be a measure
space and let $(g_n)_{n\in\Lambda}$ be complex-valued functions in
$L^4(\Omega,d\lambda)$ with $\|g_n\|_4=1$ for every $n\in\Lambda$. A quadruple $(n_{1},n_{2},n_{3},n_{4})\in\Lambda^{4}$ is said to satisfy
    \begin{enumerate}
       \item The \textnormal{admissibility condition} for $(g_n)_{n\in\Lambda}$ if
    \begin{equation}\label{adm-cond}
    \int_\Omega g_{n_1}\overline{g_{n_2}}g_{n_3}
                     \overline{g_{n_4}}\,d\lambda\neq 0.
\end{equation}
        \item The \textnormal{parallelogram condition} if
        \begin{equation}\label{paralellogram-cond}
            n_1+n_3=n_2+n_4.
        \end{equation}
        \item The \textnormal{angle condition} with constant $C_{\ast}\geq 0$ if
        \begin{equation}\label{angle-cond}
            |(n_{2}-n_{1})\cdot(n_{4}-n_{1})|\leq C_{\ast}\max\{|n_{2}-n_{1}|,|n_{4}-n_{1}|\}.
        \end{equation}
    \end{enumerate}
\end{definition}

\subsection*{Main result and corollary} The main result of this manuscript is the following:

\begin{theorem}[Entropy inequality]\label{mainthm} Let $(\Omega,\lambda)$ be a measure
space and let $(g_n)_{n\in\Lambda}$ be complex-valued functions in
$L^4(\Omega,d\lambda)$ with $\|g_n\|_4=1$. Assume that there exists $C_{\ast}\geq 0$ such that for every $(n_1,n_2,n_3,n_4)\in\Lambda^{4}$, the admissibility condition \eqref{adm-cond} implies the parallelogram \eqref{paralellogram-cond} and angle \eqref{angle-cond} conditions. Then for every probability vector $p=(p_n)_{n\in\Lambda}$,
\begin{equation}\label{entropy}
 \E(p):=\left\|\sum_{n\in\Lambda}\sqrt{p_n}\,g_n\right\|_4^4
 \le 1+C(C_*)\HH(p).
\end{equation}
If $C_*=0$, \eqref{separationcond} can be dropped and one may take $C(0)=2$.
\end{theorem}

As a consequence of the previous theorem, we have the following:
\begin{corollary}[Sharp $\ell^{2}$ decoupling inequality for the paraboloid in $\mathbb{R}^{3}$]\label{dec-corollary} For all $R\geq 1$,
\begin{equation}
    D_{3,4}(R)\lesssim(\log{(1+R)})^{1/4}.
\end{equation}
\end{corollary}

\subsection*{Structure of the paper} This paper is organised as follows. The main result, Theorem \ref{mainthm}, is proved in Section \ref{sec-main-thm} assuming Lemma \ref{key}, which is proved in Section \ref{sec-key-lemma}. Section \ref{technical-section} proves Lemma \ref{nondegenerate-matrix}, which is also needed in the proof of Lemma \ref{key}. Finally, in Section \ref{section-decoupling-thm} we prove Corollary \ref{dec-corollary}.

\subsection*{Usage of AI declaration} The authors used ChatGPT 6 Pro to explore a completely different approach to Conjecture \ref{main-dec} based on their joint unpublished work. The core ideas of the proof presented here were suggested as an alternative to their approach, and autonomously found by ChatGPT 6 Pro. The authors rewrote this argument in their own words, simplified many steps and added several remarks of their own to contextualise it. In the final stages of the writeup, they learned that the paper \cite{Lai-Xu} had been announced on arXiv on December 17, 2026, with some of the same main ideas used here. ChatGPT 6 Pro was also used to edit, fix typos and improve certain aspects of the exposition.

\section{Proof of Theorem \ref{mainthm}}\label{sec-main-thm}

The proof of Theorem \ref{mainthm} is an elementary variational argument once one establishes a key lower bound on a certain quartic form. For $K>0$, define the function $\Phi_K:\Delta_{\#\Lambda}\longrightarrow\mathbb{R}$ by
\begin{equation*}
    \Phi_{K}(q):=\E(q)-K\HH(q).
\end{equation*}
By continuity and compactness, $\Phi_K$ has a maximiser $p^{\ast}\in\Delta_{\#\Lambda}$, whose coordinates we denote by $(p_{n})_{n\in\Lambda}$ for simplicity. Define $S:=\{n:p_n^\ast>0\}$ and
\begin{align*}
 c&=\sum_n p_n n,& v_n&=n-c,& \sigma^2&=\sum_n p_n|v_n|^2 ,\\
 f_n&=\sqrt{p_n}\,g_n,& F&=\sum_n f_n,& G&=\sum_n v_n f_n .
\end{align*}
Here $c$ is the centre of mass and $v_n$ is the displacement of $n$
from that centre. For $z\in B(0,\delta)\subset\mathbb{R}^{2}$, we perturb $p^{\ast}$ by setting
\[
 p_n(z)=p_n(1+z\cdot v_n).
\]
Here $\delta>0$ is sufficiently small so that $1+z\cdot v_n>0$ for every $n\in S$.
Since $\sum_n p_n v_n=0$, we have $\sum_n p_n(z)=1$.

\begin{claim}\label{claim1-14122026}
    Under the hypotheses of Theorem \ref{mainthm},
    \begin{equation}
        \left.\Delta_z\Phi_K(p(z))\right|_{z=0}=2\re\int_\Omega \overline F^{\,2}(G\cdot G)\,d\lambda+K\sigma^2.
    \end{equation}
    Here $G\cdot G=G_1^2+G_2^2$.
\end{claim}
\begin{proof} For each $\mathbf{n}=(n_1,n_2,n_3,n_4)\in S^4$, set
\[
 I_{\mathbf n}
 =\int_\Omega f_{n_1}\overline{f_{n_2}}
                    f_{n_3}\overline{f_{n_4}}\,d\lambda,
 \qquad
 P_{\mathbf n}(z)=\prod_{i=1}^4(1+z\cdot v_{n_i})^{1/2}.
\]
This way, $\E(p(z))=\sum_{\mathbf n\in S^4}I_{\mathbf n}P_{\mathbf n}(z)$. Elementary calculus and condition \eqref{paralellogram-cond} give
\[ \left.\Delta_z\E(p(z))\right|_{z=0}
 =\sum_{\mathbf n\in S^4}
  (v_{n_1}\cdot v_{n_3}+v_{n_2}\cdot v_{n_4})I_{\mathbf n}=2\re\int_\Omega \overline F^{\,2}(G\cdot G)\,d\lambda.
\]
On the other hand, it is straightforward to check that $\left.\Delta_z\HH(p(z))\right|_{z=0}
 =-\sigma^{2}$, which concludes the proof of the claim.
\end{proof}

The following key lemma (which will be proved in Section \ref{sec-key-lemma}) is the main ingredient of the proof:

\begin{lemma}\label{key}
Under the hypotheses of Theorem~\ref{mainthm}, let $p$ be a probability vector and define
$c$, $v_n$, $\sigma^2$, $f_n$, $F$ and $G$
as above. Then there exists a finite
constant $C_1(C_*)\geq 1$, depending only on $C_*$, such that
\begin{equation}\label{quartic}
 \LL:=\re\int_\Omega \overline F^{\,2}(G\cdot G)\,d\lambda
       \ge -C_1(C_*)\sigma^2 .
\end{equation}
If $C_{\ast}=0$, one may take $C_1(0)=1$.
\end{lemma}

Indeed, let $K>2C_{1}(C_{\ast})$. Since $\Phi_{K}(p(z))$ has a maximum at the interior point $z=0$,

\[
 \left.\frac{\partial^2}{\partial z_a^2}
       \Phi_K(p(z))\right|_{z=0}\le0,
 \quad a=1,2.
\]
Summing these two inequalities and applying Lemma~\ref{key} gives
\begin{equation*}
0\ge\left.\Delta_z\Phi_K(p(z))\right|_{z=0}\ge\bigl(K-2C_1(C_*)\bigr)\sigma^2.
\end{equation*}
Because $K-2C_1(C_*)>0$, we have $\sigma^2=0$. Thus
\[
 0=\sum_{n\in S}p_n^\ast|n-c|^2,
 \qquad p_n^\ast>0\ (n\in S)
 \quad\Longrightarrow\quad n=c\ \text{for every }n\in S.
\]
This means that $S$ consists of a single point $S=\{n_0\}$, and therefore $p_{n_0}^\ast=1$.
At this vertex,
\[
 \E(p^\ast)=\|g_{n_0}\|_4^4=1,
 \qquad \HH(p^\ast)=0,
 \qquad \max\Phi_K=\Phi_K(p^\ast)=1.
\]
Since $\Phi_K(q)\leq\Phi_K(p^\ast)=1$ for every $q\in\Delta_{\#\Lambda}$, we conclude that
\begin{equation*}
    \E(q)\leq 1+K\HH(q).
\end{equation*}
Let $C:=2C_{1}(C_{\ast})$. Taking the limit $K\rightarrow 2C_{1}(C_{\ast})$ on the right-hand side finishes the proof.

\begin{rmk}
Lemma \ref{key} fails in higher dimensions, even when $C_*=0$. Indeed, the variational argument above is dimension-independent, so a corresponding lower bound on $\LL$ in $\R^3$ would imply the entropy inequality in that dimension. To see why this cannot happen, take $\Lambda=\{1,\ldots,N\}^3$ and consider, on $\mathbb{T}^4$ equipped with the normalised Haar measure, the functions
\[
 g_n(x,t)=e^{2\pi i(n\cdot x+|n|^2t)}.
\]
By orthogonality, every admissible quadruple
satisfies the parallelogram and angle conditions \eqref{paralellogram-cond} and \eqref{angle-cond}, respectively, with $C_*=0$. For $p_n=N^{-3}$, we have $\HH(p)=3\log N$, whereas Plancherel and Cauchy--Schwarz give
\[
 \E(p)=N^{-6}\sum_\zeta r(\zeta)^2
 \gtrsim N,
\]
where $r(\zeta)$ counts the ordered pairs
$(n,m)\in\Lambda^2$ satisfying
$(n+m,|n|^2+|m|^2)=\zeta$. Here we have used
$\sum_\zeta r(\zeta)=N^6$ and $\#\supp r\lesssim N^5$. This contradicts the entropy inequality. By embedding $\R^3$ into $\R^s$, the same counterexample applies in every dimension $s\geq3$.
\end{rmk}

\section{Proof of Lemma \ref{key}}\label{sec-key-lemma}

For $U\in\Lambda-\Lambda$, set
$S_U=\{n\in\Lambda:n+U\in\Lambda\}$ and, for
$n,m\in S_U$, write
\[
 I(n,m,U)=\int_\Omega f_n\overline{f_{n+U}}
 f_{m+U}\overline{f_m}\,d\lambda.
\]
Throughout this section, sums over $U$ are taken over $\Lambda-\Lambda$. By the parallelogram condition, we have
 \[\LL=\operatorname{Re}\sum_U\sum_{n,m\in S_U}(v_n\cdot v_{m+U})\,I(n,m,U),
\]
where we are summing over all ordered parallelograms
$n,n+U,m+U,m$ in $\Lambda$, allowing repeated vertices. We now observe that if we had $(v_n\cdot v_{m})$ instead of $(v_n\cdot v_{m+U})$, we would be done, as
\begin{equation}\label{ineq1-21122026}
\operatorname{Re}\sum_U\sum_{n,m\in S_U}
(v_n\cdot v_m)I(n,m,U)=\sum_U\int_\Omega
\left|\sum_{n\in S_U}v_n f_n\overline{f_{n+U}}\right|^2\,d\lambda\geq 0.
\end{equation}
This suggests seeking an orthogonal projection under which \(v_{m+U}\) and \(v_m\) have the same image. Indeed, calling such a projection $\pi$ for now, this would imply
\begin{equation*}
    v_{n}\cdot \pi (v_{m+U})=v_{n}\cdot \pi^{\ast}\pi(v_{m+U})=\pi(v_{n})\cdot\pi(v_{m+U})=\pi(v_{n})\cdot\pi(v_{m})
\end{equation*}
and a computation analogous to \eqref{ineq1-21122026} would hold.

For $U\in \R^2$, $U\ne0$, let $\Pi_{U^{\perp}}$ project orthogonally onto $U^\perp$.
When $U=0$, we adopt the convention
$\Pi_{U^\perp}=0$. When $U,V$ are nonzero and perpendicular, we have
$$\Id=\Pi_{U^{\perp}}+\Pi_{V^{\perp}}.$$
For general angles, we define the deviation from the perpendicular case by
\[
 \mathcal R(U,V)=(\Id-\Pi_{U^{\perp}})-\Pi_{V^{\perp}} .
\]
The projections $\Pi_{U^{\perp}}$ and $\Pi_{V^{\perp}}$ will play the role of the generic $\pi$ above. We will break the proof of Lemma \ref{key} in two parts: first, we show that it suffices to control the part of $\LL$ that contains the deviation $\mathcal{R}(U,V)$, and then we control this term.

\subsection{A first reduction} The following lemma reduces Lemma \ref{key} to controlling the angular error.

\begin{lemma}\label{lem:two-squares}
Let $\Lambda\subset\R^2$ be finite and let
$p=(p_n)_{n\in\Lambda}$ be a probability vector. Let $(f_n)_{n\in\Lambda}$ be a family in $L^4(\Omega,\lambda)$ such that  the admissibility condition \eqref{adm-cond} for $f_n$ implies the parallelogram condition \eqref{paralellogram-cond} and \(\|f_n\|_4^2\leq p_n\) for every $n$. Define $c$, $v_n$, $\sigma^2$, $F$ and $G$
as in Section~\ref{sec-main-thm}, using this
family $(f_n)_{n\in\Lambda}$. Then 
\begin{equation}\label{squares}
\LL\ge-\sigma^2+\mathcal E_{\rm ang},
\end{equation}
where 
\[
 \mathcal E_{\rm ang}
  =\re
\sum_{U\ne0}\ \sum_{\substack{n,m\in S_U\\m\ne n}}
     v_n^{\mathsf T}\mathcal R(U,m-n)v_{m+U}\,I(n,m,U).
\]

\end{lemma}

\begin{proof}
Write $V=m-n$. For each parallelogram we split
\[
 v_n\cdot v_{m+U}
 =(\Pi_{U^{\perp}}v_n)\cdot(\Pi_{U^{\perp}}v_{m})
 +(\Pi_{V^{\perp}}v_n)\cdot(\Pi_{V^{\perp}}v_{n+U})
 +v_n^{\mathsf T}\mathcal R(U,V)v_{m+U}.
\]
Indeed, we have
\begin{equation}\label{edge}
v_n^{\mathsf T}\Pi_{U^{\perp}}v_{m+U}=v_n^{\mathsf T}\Pi_{U^{\perp}}(v_{m}+U)=(\Pi_{U^{\perp}}v_n)\cdot(\Pi_{U^{\perp}}v_m).
\end{equation}
We now multiply the decomposition by $I(n,m,U)$ and sum. The first term gives 
\[
\sum_{U\ne0}\int_\Omega
      \left|\sum_{n\in S_U}\Pi_{U^{\perp}}v_n f_n\overline{f_{n+U}}\right|^2
       d\lambda\ge0.
\]
 The second term
gives the same contribution because $I(n,m,U)=I(n,n+U,V)$ and the change of variables \[
(n,m,U)\longmapsto(n,n+U,m-n)
\] is a bijection. Hence,
\begin{align*}
\LL &\geq \re \sum_{n,m,U}v_n^{\mathsf T}\mathcal R(U,V)v_{m+U} I(n,m,U)\\
&=  \mathcal E_{\rm ang}+ \re\sum_{\substack{n,m,U\\ U=0 \;\mbox{or}\; m-n=0}} v_n^{\mathsf T}\mathcal R(U,m-n)v_{m+U}\,I(n,m,U).
\end{align*}
For \(U\neq 0\) and \(V=0\), we have
\[
\mathcal R(U,0)=\mathrm{Id}-\Pi_{U^{\perp}}=:P_U,
\]
which is the orthogonal projection onto the line spanned by \(U\). In particular, \(P_UU=U\). Hence,
\[
\begin{aligned}
v_n^{\mathsf T}\mathcal R(U,0)v_{n+U}=(P_Uv_n)\cdot(P_Uv_n+U)
&=\left|P_Uv_n+\frac U2\right|^2
-\frac{|U|^2}{4}\\
&\geq-\frac{|U|^2}{4}.
\end{aligned}
\]
Consequently,
\[
 \begin{aligned}
 \sum_{U\ne0}\sum_{n\in S_U}
 v_n^{\mathsf T}\mathcal R(U,0)v_{n+U}\,I(n,n,U)
  &\ge -\frac14\sum_{U\ne0}\sum_{n\in S_U}|U|^2\int_\Omega |f_n|^2|f_{n+U}|^2\,d\lambda\\
  &\ge -\frac14\sum_{U\ne0}\sum_{n\in S_U}|U|^2\|f_n\|_4^2\|f_{n+U}\|_4^2\\
&\ge -\frac14\sum_{U\ne0}\sum_{n\in S_U}|U|^2p_np_{n+U}\\
 &=-\frac14\sum_{n,k\in\Lambda}|n-k|^2p_np_k .
 \end{aligned}
\]
 Using $n-k=v_n-v_k$, 
$\sum_n p_n=1$ and $\sum_n p_nv_n=0$, we obtain
\begin{equation}\label{deg}
 \begin{aligned}
 \sum_{U\ne0}\sum_{n\in S_U}
 v_n^{\mathsf T}\mathcal R(U,0)v_{n+U}\,I(n,n,U)
  &\ge -\tfrac14\sum_{n,k\in\Lambda}p_np_k|v_n-v_k|^2\\
 &=-\tfrac12\sum_n p_n|v_n|^2+\tfrac12\left|\sum_n p_nv_n\right|^2
 =-\tfrac12 \sigma^2.
 \end{aligned}
\end{equation}
Now, as $v_n^{\mathsf T}\mathcal R(U,m-n)v_{m+U}\,I(n,m,U)$ is symmetric in $U$ and $V$, the same argument applies to the case $U=0$ and $V\ne0$. For the case $U=V=0$, we have $\mathcal R(0,0)=\mathrm{Id}$.
Thus,
\[
v_n^{\mathsf T}\mathcal R(0,0)v_n
=v_n^{\mathsf T}v_n=|v_n|^2.
\]
Also,\[
\begin{aligned}
I(n,n,0)=\int_\Omega f_n\overline{f_n}f_n\overline{f_n}\,d\lambda=\|f_n\|_4^4.
\end{aligned}
\]
Multiplying the two factors, we derive\[
v_n^{\mathsf T}\mathcal R(0,0)v_{n}\,I(n,n,0) =|v_n|^2\|f_n\|_4^4\geq0.
\]
The lemma follows by combining these estimates.
\end{proof}

\subsection{Controlling \texorpdfstring{$\mathcal E_{\rm ang}$}{the angular error}}

By Lemma \ref{lem:two-squares}, it remains to show that
\[
 |\mathcal E_{\rm ang}|\lesssim_{C_*}\sigma^2.
\]
First, observe that if $C_*=0$, then every
nondegenerate admissible parallelogram has
perpendicular sides. Thus, $\mathcal R(U,m-n)=0$ whenever $U\neq 0$, $m\neq n$ and
$I(n,m,U)\neq 0$. Consequently, $\mathcal E_{\rm ang}=0$, and \eqref{squares} gives $\LL\geq-\sigma^2$ without using the separation condition. Henceforth, we assume $C_*>0$.

We split the angular error according to the relative lengths
of the sides of the parallelogram:
\[
 \mathcal E_{\rm ang}
 =\mathcal E_{\rm ang}^{\leq}
  +\mathcal E_{\rm ang}^{>},
\]
where
\begin{align*}
 \mathcal E_{\rm ang}^{\leq}
 &:=\re\sum_{U\neq 0}
 \sum_{\substack{n,m\in S_U\\0<|m-n|\leq |U|}}
 v_n^{\mathsf T}\mathcal R(U,m-n)v_{m+U}
 I(n,m,U),\\
 \mathcal E_{\rm ang}^{>}
 &:=\re\sum_{U\neq 0}
 \sum_{\substack{n,m\in S_U\\|m-n|>|U|}}
 v_n^{\mathsf T}\mathcal R(U,m-n)v_{m+U}
 I(n,m,U).
\end{align*}
It suffices to estimate $\mathcal E_{\rm ang}^{\leq}$.
Indeed, by interchanging the roles of the side vectors
$U$ and $V=m-n$ through the change of variables
\[
 (n,m,U)\longmapsto(n,n+U,m-n),
\]
the term $\mathcal E_{\rm ang}^{>}$ takes the same form
as $\mathcal E_{\rm ang}^{\leq}$, with the truncation
$0<|m-n|\leq |U|$ replaced by $0<|m-n|<|U|$.
Thus, the same argument applies to both terms.

\subsubsection{Computing and understanding
\texorpdfstring{$\mathcal R(U,V)$}{R(U,V)}}

We now compute the remainder matrix that appears in $\mathcal E_{\rm ang}^{\leq}$.
Fix $U\neq 0$, write $u=|U|$, and consider
$n,m\in S_U$ such that $0<|m-n|\leq u$.
Set $V=m-n$.

We use orthonormal coordinates with origin $c$ and first axis $e_U=U/u$. For each $n\in\Lambda$, write $v_n=(x_n,y_n)$ and set
$k_n=\lfloor x_n\rfloor$. In these coordinates,
\[
 U=(u,0),\qquad
 V=(a,b)=(x_m-x_n,y_m-y_n).
\]
The projection formula gives
\[
 \Pi_{U^\perp}
 =\begin{pmatrix}0&0\\0&1\end{pmatrix},
 \qquad
 \Pi_{V^\perp}
 =\frac1{a^2+b^2}
 \begin{pmatrix}
 b^2&-ab\\
 -ab&a^2
 \end{pmatrix}.
\]
Subtracting these two matrices from $\Id$ yields
\begin{equation}\label{matrix}
 \mathcal R(U,V)
 =\frac1{a^2+b^2}
 \begin{pmatrix}
 a^2&ab\\
 ab&-a^2
 \end{pmatrix}.
\end{equation}
Moreover, whenever $I(n,m,U)\neq 0$, the angle condition \eqref{angle-cond} implies that
\[
 |a|
 =\frac{|U\cdot V|}{u}
 \leq C_*\frac{\max\{|U|,|V|\}}{u}
 =C_*.
\]
In particular,
\[
 |k_m-k_n|
 \leq |x_m-x_n|+1
 \leq C_*+1.
\]
Thus, setting $K_0=\lceil C_*\rceil+1$, we may restrict the sum defining $\mathcal E_{\rm ang}^{\leq}$ to pairs $n,m\in S_U$ satisfying $|k_m-k_n|\leq K_0$.

\begin{rmk}\label{rmk1-211226} Before proceeding, let us understand why a more delicate argument is needed to estimate $\mathcal E_{\rm ang}^{\leq}$. For fixed $U\neq 0$, write $d_n=f_n\overline{f_{n+U}}$, so that
\[
 I(n,m,U)=\int_\Omega d_n\overline{d_m}\,d\lambda.
\]
Recall that the only nonzero contributions to
$\mathcal E_{\rm ang}^{\leq}$ come from pairs in
\[
 \mathcal A_U:=\{(n,m)\in S_U^2:
 0<|m-n|\leq |U|,\ |k_m-k_n|\leq K_0\}.
\]
Taking absolute values in the expression for
$\mathcal E_{\rm ang}^{\leq}$, we obtain
\begin{equation*}
 |\mathcal E_{\rm ang}^{\leq}|\leq\sum_{U\neq 0}\sum_{(n,m)\in\mathcal A_U}\|\mathcal R(U,m-n)\|_{\rm op}
 \int_\Omega |v_n||d_n||v_{m+U}||d_m|\,d\lambda.
\end{equation*}
Using the inequality $2AB\leq A^2+B^2$ and the symmetry
$\mathcal R(U,m-n)=\mathcal R(U,n-m)$, we obtain
\begin{equation}\label{absolute-estimate}
 |\mathcal E_{\rm ang}^{\leq}|
 \leq \frac12\sum_{U\neq 0}M_U
 \sum_{n\in S_U}
 (|v_n|^2+|v_{n+U}|^2)p_np_{n+U},
\end{equation}
where
\[
 M_U:=\sup_{n\in S_U}
 \sum_{\substack{m\in S_U\\(n,m)\in\mathcal A_U}}
 \|\mathcal R(U,m-n)\|_{\rm op},
\]
and we have used Cauchy-Schwarz to estimate
$\int_\Omega |d_n|^2\,d\lambda\leq p_np_{n+U}$.
Since
\[
 \sum_{U\neq 0}\sum_{n\in S_U}
 (|v_n|^2+|v_{n+U}|^2)p_np_{n+U}
 \leq 2\sigma^2,
\]
a bound on $M_U$ independent of $U$ would suffice to conclude.

However, the diagonal and off-diagonal entries of
the matrix in \eqref{matrix} exhibit different rates
of decay. Since $|a|\leq K_0+1$, for large $|b|$ we have
\[
 \frac{a^2}{a^2+b^2}=O_{K_0}(|b|^{-2}),
 \qquad
 \frac{ab}{a^2+b^2}
 =\frac{a}{b}+O_{K_0}(|b|^{-3}).
\]
For fixed $n$, the restriction $|k_m-k_n|\leq K_0$ confines the points $m$ to a vertical strip of bounded width. By the separation condition, each horizontal
slice of unit height in this strip contains
$O_{K_0}(1)$ points. Thus, the absolute row sums of the diagonal entries are uniformly bounded, whereas the slower decay of the off-diagonal entries gives only
\[
 M_U\lesssim_{K_0}
 \sum_{j=0}^{\lceil |U|\rceil}\frac1{1+j}
 \lesssim_{K_0}\log(2+|U|).
\]
The absolute sum of the off-diagonal entries can indeed grow logarithmically, as can be seen by taking $a$ fixed and nonzero and letting $b$ range over consecutive positive integers.

Consequently, the direct estimate
\eqref{absolute-estimate} may give an undesired logarithmic loss. The following lemma avoids this loss.
\end{rmk}

\begin{lemma}\label{nondegenerate-matrix} Assume \eqref{separationcond}. Fix $U\ne0$ with $S_U\ne\varnothing$ and an integer $K_0\ge1$. Use the orthonormal coordinates with origin $c$ and first axis $U/|U|$ introduced above, and set $k_n=\lfloor x_n\rfloor$. For $n,m\in S_U$, define the real $2\times2$ matrices
\[
 \mathcal K^U_{nm}=
 \begin{cases}
  \mathcal R(U,m-n),
  &0<|m-n|\le|U|,\quad |k_m-k_n|\le K_0,\\
  0,&\text{otherwise},
 \end{cases}
\]
where $\mathcal{R}(U,V)$ is given by \eqref{matrix}. There exists a constant $C=C(K_0)>0$, independent of
$c$ and $U$, such that, for every pair of families
$\alpha=(\alpha_n)_{n\in S_{U}}$ and
$\beta=(\beta_n)_{n\in S_{U}}$ of vectors in $\mathbb C^2$,
\begin{equation}\label{nondegenerate-bilinear}
 \left|
\langle
 \alpha,\mathcal K^U
\beta\rangle
 \right|
 \le C\sum_{n\in S_U}
       \bigl(|\alpha_n|^2+|\beta_n|^2\bigr).
\end{equation}
The same estimate holds if the condition
$0<|m-n|\le|U|$ is replaced by $0<|m-n|<|U|$.
\end{lemma}

The proof is given in Section \ref{technical-section} as a consequence of Lemma~\ref{strip}. To avoid the logarithmic loss we just discussed, we will use the well-known fact that the discrete Hilbert transform is bounded on $\ell^{2}(\mathbb{Z})$.

\subsubsection{Controlling
\texorpdfstring{$\mathcal E_{\rm ang}^{\leq}$}{the angular error (short side)}
with Lemma \ref{nondegenerate-matrix}}

Fix $U\neq 0$ with $S_U\neq\varnothing$ and, for each $n\in S_U$, set (as in Remark \ref{rmk1-211226}) $d_n=f_n\overline{f_{n+U}}$. We can then write
\[
 I(n,m,U)
 =\int_\Omega d_n\overline{d_m}\,d\lambda.
\]
For each $\omega\in\Omega$, define the vectors
\[
 \alpha_n(\omega)=v_n\overline{d_n(\omega)},
 \qquad
 \beta_n(\omega)=v_{n+U}\overline{d_n(\omega)},
 \qquad n\in S_U.
\]
Using the Hermitian inner product $\langle\alpha,\beta\rangle
 =\sum_{n\in S_U}
   \overline{\alpha_n}^{\mathsf T}\beta_n$,
\[
 \overline{\alpha_n}^{\mathsf T}
 \mathcal R(U,m-n)\beta_m
 =
 v_n^{\mathsf T}\mathcal R(U,m-n)v_{m+U}
 d_n\overline{d_m}.
\]

Recall that the only nonzero contributions to
$\mathcal E_{\rm ang}^{\leq}$ arise from pairs
$n,m\in S_U$ satisfying both
\[
 0<|m-n|\leq |U|,
 \qquad
 |k_m-k_n|\leq K_0.
\]
Thus, with the matrix $\mathcal K^U$ defined in
Lemma \ref{nondegenerate-matrix}, we have
\[
 \mathcal E_{\rm ang}^{\leq}
 =\re\sum_{U\neq 0}\int_\Omega
 \langle\alpha(\omega),
 \mathcal K^U\beta(\omega)\rangle\,d\lambda(\omega).
\]
Applying Lemma \ref{nondegenerate-matrix} pointwise
and integrating, we obtain
\begin{equation*}
 |\mathcal E_{\rm ang}^{\leq}|
 \leq\sum_{U\neq 0}\int_\Omega
 |\langle\alpha,\mathcal K^U\beta\rangle|\,d\lambda\leq C(K_0)
 \sum_{U\neq 0}\sum_{n\in S_U}
 \bigl(|v_n|^2+|v_{n+U}|^2\bigr)
 \int_\Omega |f_n|^2|f_{n+U}|^2\,d\lambda.
\end{equation*}
By Cauchy-Schwarz and the bound
$\|f_n\|_4^2\leq p_n$, it follows that
\[
 |\mathcal E_{\rm ang}^{\leq}|
 \leq C(K_0)
 \sum_{U\neq 0}\sum_{n\in S_U}
 \bigl(|v_n|^2+|v_{n+U}|^2\bigr)p_np_{n+U}.
\]

We now observe that the map $(n,U)\mapsto(n,n+U)$ is a bijection between pairs satisfying $U\neq 0$, $n\in S_U$, and ordered pairs of distinct points of $\Lambda$. Hence,
\begin{equation*}
 \sum_{U\neq 0}\sum_{n\in S_U}
 \bigl(|v_n|^2+|v_{n+U}|^2\bigr)p_np_{n+U}=
 \sum_{\substack{n,k\in\Lambda\\ n\neq k}}
 \bigl(|v_n|^2+|v_k|^2\bigr)p_np_k\leq
 2\sigma^2,
\end{equation*}
which shows that $|\mathcal E_{\rm ang}^{\leq}|
 \leq 2C(K_0)\sigma^2$.
An analogous argument shows that the same estimate holds for $\mathcal E_{\rm ang}^{>}$. Thus,
\[
 |\mathcal E_{\rm ang}|
 \leq 4C(K_0)\sigma^2.
\]
Recalling \eqref{squares}, we conclude that
\[
 \LL\geq-\bigl(1+4C(K_0)\bigr)\sigma^2.
\]
Since $K_0=\lceil C_*\rceil+1$, the constant on
the right-hand side depends only on $C_*$.
This completes the proof of Lemma \ref{key}.

\section{Proof of Lemma \ref{nondegenerate-matrix}}\label{technical-section}

We first establish an auxiliary result, from which Lemma \ref{nondegenerate-matrix} will follow. It shows that the two scalar kernels appearing in the remainder matrix \eqref{matrix} define bounded operators on $\ell^2$, with bounds independent of the truncation radius $u$
and the set $S$. In particular, this allows us to avoid the logarithmic loss discussed in Remark \ref{rmk1-211226}. \textit{The only additional analytic input in the proof
of the abstract entropy inequality is the
$\ell^2$-boundedness of the discrete Hilbert
transform.}

\begin{lemma}\label{strip}
Let $S\subset\R^2$ be finite and $1$-separated. Fix orthonormal
coordinates $(x,y)$, a positive integer $K_0$ and a real number $u\ge1$.
For $n,m\in S$ write $(a,b)=(x_m-x_n,y_m-y_n)$ and put
\[
 L_{nm}=\ind_{\{|\lfloor x_m\rfloor-\lfloor x_n\rfloor|\le K_0\}}
        \ind_{\{0<|m-n|\le u\}} .
\]
The two matrices with entries
\begin{equation}\label{kernels}
 L_{nm}\frac{a^2}{a^2+b^2},\qquad
 L_{nm}\frac{ab}{a^2+b^2}
\end{equation}
and zero diagonal have operator norm on $\ell^2(S)$ bounded by
$C(K_0)$, uniformly in $u$ and $S$. The same conclusion holds with
the strict truncation $0<|m-n|<u$.
\end{lemma}

\begin{proof} Let $K=(K_{nm})_{n,m\in S}$ denote either of the two matrices in \eqref{kernels}, with $K_{nn}=0$. By duality, it suffices to prove that
\begin{equation}\label{strip-bilinear}
 \left|\sum_{n,m\in S}
 \overline{g_n}K_{nm}f_m\right|
 \lesssim_{K_0}
 \|g\|_{\ell^2(S)}\|f\|_{\ell^2(S)}
\end{equation}
for every $f,g\in\ell^2(S)$. We start by partitioning $S$ into the sets
\[
 Q_{k,\ell}
 =S\cap\bigl([k,k+1)\times[\ell u,(\ell+1)u)\bigr),
 \qquad k,\ell\in\Z.
\]
If $n\in Q_{k,\ell}$, $m\in Q_{k',\ell'}$
and $K_{nm}\neq 0$, then $|k-k'|\leq K_0$ and $|\ell-\ell'|\leq 1$. To establish \eqref{strip-bilinear}, it suffices to show that, for every pair $(Q_{k,\ell},Q_{k',\ell'})$ as above,
\begin{equation}\label{rectangle-estimate}
 \left|
 \sum_{n\in Q_{k,\ell}}
 \sum_{m\in Q_{k',\ell'}}
 \overline{g_n}K_{nm}f_m
 \right|
 \lesssim_{K_0}
 \|g\|_{\ell^2(Q_{k,\ell})}
 \|f\|_{\ell^2(Q_{k',\ell'})}.
\end{equation}
Indeed, for fixed $r=k'-k$ and $s=\ell'-\ell$, summing the right-hand side of \eqref{rectangle-estimate} over $k,\ell$ and
applying Cauchy--Schwarz gives
\begin{equation*}
 \sum_{k,\ell}
 \|g\|_{\ell^2(Q_{k,\ell})}
 \|f\|_{\ell^2(Q_{k+r,\ell+s})}\leq
 \|g\|_{\ell^2(S)}\|f\|_{\ell^2(S)}.
\end{equation*}
Since there are at most $3(2K_0+1)$ possible
choices of $(r,s)$, summing over them gives \eqref{strip-bilinear}.

We now prove \eqref{rectangle-estimate}. Fix a pair $Q_{k,\ell}$ and $Q_{k',\ell'}$ satisfying 
\[
|k-k'|\leq K_0,\qquad |\ell-\ell'|\leq1,
\]
and set $E=Q_{k,\ell}\cup Q_{k',\ell'}$. By separation, each horizontal slice of $E$ of unit height contains $O(1)$ points, and hence $\#E=O(u)$. Since $\lfloor x_n\rfloor\in\{k,k'\}$ for every $n\in E$, we have
\[
 |\lfloor x_m\rfloor-\lfloor x_n\rfloor|
 \leq |k-k'|\leq K_0
 \qquad(n,m\in E),
\]
therefore the first indicator in the definition of $L_{nm}$ is identically one on $E\times E$.

Next, we will show that, in proving \eqref{rectangle-estimate}, we may drop the truncation $|m-n|\leq u$. This is just a technical simplification that will be convenient later, when we introduce the discrete Hilbert transform. To this end, let $\widetilde K_{nm}$
denote the kernel $a^2/(a^2+b^2)$ or $ab/(a^2+b^2)$,
according to the choice of $K_{nm}$, with zero diagonal.

For $n\in Q_{k,\ell}$ and $m\in Q_{k',\ell'}$,
the difference $\widetilde K_{nm}-K_{nm}$ is zero
unless $|m-n|>u$. Since $|a|\leq K_0+1$, for these
pairs we have (since $\max\{|a|,|b|\}\leq \sqrt{a^{2}+b^{2}}$)
\[
 |\widetilde K_{nm}-K_{nm}|
 \leq \frac{|a|}{\sqrt{a^2+b^2}}
 =\frac{|a|}{|m-n|}
 \leq\frac{K_0+1}{u}.
\]
Consequently,
\begin{align*}
 \left|
 \sum_{n\in Q_{k,\ell}}
 \sum_{m\in Q_{k',\ell'}}
 \overline{g_n}(\widetilde K_{nm}-K_{nm})f_m
 \right|&\leq\frac{K_0+1}{u}
 \left(\sum_{n\in Q_{k,\ell}}|g_n|\right)
 \left(\sum_{m\in Q_{k',\ell'}}|f_m|\right)\\
 &\qquad\leq\frac{K_0+1}{u}
 (\#Q_{k,\ell})^{1/2}(\#Q_{k',\ell'})^{1/2}
 \|g\|_{\ell^2(Q_{k,\ell})}
 \|f\|_{\ell^2(Q_{k',\ell'})}\\
 &\qquad\lesssim_{K_0}
 \|g\|_{\ell^2(Q_{k,\ell})}
 \|f\|_{\ell^2(Q_{k',\ell'})},
\end{align*}
where we used Cauchy--Schwarz and the fact that $Q_{k,\ell}$ and $Q_{k',\ell'}$ contain $O(u)$ points. The same argument applies to the strict truncation $|m-n|<u$.

The preceding estimate reduces
\eqref{rectangle-estimate} to the analogous estimate with $K_{nm}$ replaced by $\widetilde K_{nm}$. Since both $Q_{k,\ell}$ and $Q_{k',\ell'}$ are contained in $E$, it suffices to prove that the matrix $\widetilde K=(\widetilde K_{nm})_{n,m\in E}$
has operator norm on $\ell^2(E)$ bounded by a
constant depending only on $K_0$. Put
\[
 j_n=\lfloor y_n\rfloor,\qquad d=j_m-j_n.
\]
Since $|b-d|<1$ and $|a|\le K_0+1$, for $|d|\ge2$
we have
\[
 \frac{a^2}{a^2+b^2}=O_{K_0}(|d|^{-2}),
 \qquad
 \frac{ab}{a^2+b^2}
 =\frac{a}{b}+O_{K_0}(|d|^{-3})
 =\frac{a}{d}+O_{K_0}(|d|^{-2}).
\]
Denote by $A$ and $B$ the matrices on $\ell^2(E)$
with entries
\[
 A_{nm}=\frac{a^2}{a^2+b^2},
 \qquad
 B_{nm}=\frac{ab}{a^2+b^2},
\]
and zero diagonal. We decompose $B=T+(B-T)$,
where
\[
 T_{nm}=
 \begin{cases}
 \dfrac{x_m-x_n}{j_m-j_n},&j_m\ne j_n,\\[4pt]
 0,&j_m=j_n.
 \end{cases}
\]
The preceding estimates show that, for $|d|\geq2$,
\[
 |A_{nm}|+|B_{nm}-T_{nm}|
 \lesssim_{K_0}|d|^{-2}.
\]
For $|d|\leq1$, all three entries $A_{nm}$,
$B_{nm}$ and $T_{nm}$ are uniformly bounded.
Combining these observations, we obtain
\[
 |A_{nm}|+|B_{nm}-T_{nm}|
 \lesssim_{K_0}
 \frac{1}{1+|j_m-j_n|^2}.
\]
Since $S$ is $1$-separated and $E$ is contained in the union of two rectangles of unit width, for every $j\in\Z$ there are $O(1)$ points $m\in E$ satisfying $j_m=j$. This way, for every $n\in E$,
\[
 \sum_{m\in E}
 \bigl(|A_{nm}|+|B_{nm}-T_{nm}|\bigr)
 \lesssim_{K_0}
 \sum_{j\in\Z}\frac{1}{1+|j-j_n|^2}
 \lesssim_{K_0}1.
\]
The same estimate holds when summing over $n$ for
fixed $m$. By Schur's test, it follows that
\[
 \|A\|_{\ell^2(E)\to\ell^2(E)}
 +\|B-T\|_{\ell^2(E)\to\ell^2(E)}
 \lesssim_{K_0}1.
\]
Thus, since $B=T+(B-T)$, it remains only to prove that $T$ is uniformly bounded on $\ell^2(E)$. Define the `sum projection' $P:\ell^2(E)\to\ell^2(\Z)$ and the `multiplication' $X:\ell^2(E)\to\ell^2(E)$ by
\[
 (Pf)(j)=\sum_{\substack{n\in E\\j_n=j}}f_n,
 \qquad (Xf)_n=(x_n-k)f_n.
\]
By Cauchy--Schwarz and the bounded number of
points at each height, $\|P\|\lesssim1$.
Also, $\|X\|\le K_0+1$.
Let $H$ be the discrete Hilbert transform
\[
 (Hg)(j)=\sum_{i\ne j}\frac{g(i)}{j-i}.
\]
This operator is bounded on $\ell^2(\Z)$
(see, for instance, \cite[Theorem~1.1]{BK}
with $p=2$). The idea is to express $T$ as a difference of two compositions involving the discrete Hilbert transform and the bounded operators $P$, $P^*$ and $X$. Indeed, one can immediately verify that
\[
 \bigl((XP^*HP-P^*HPX)f\bigr)_n
 =\sum_{j_m\ne j_n}
 \frac{x_m-x_n}{j_m-j_n}f_m
 =(Tf)_n.
\]
Thus, $T=XP^*HP-P^*HPX$. Consequently, $\|T\|\le 2\|X\|\|P\|^2\|H\|
 \lesssim_{K_0}1$. This proves \eqref{rectangle-estimate} and hence \eqref{strip-bilinear}, completing the proof.
\end{proof}

We conclude this section with the proof of Lemma~\ref{nondegenerate-matrix}.

\begin{proof}[Proof of Lemma~\ref{nondegenerate-matrix}]
Apply Lemma~\ref{strip} with $S=S_U$, $u=|U|$ and
the coordinates used in \eqref{matrix}.
Since $S_U\ne\varnothing$ and $U\ne0$, the separation condition \eqref{separationcond} gives $|U|\ge1$. Writing $A$ and $B$ for the two matrices in \eqref{kernels}, we obtain
\[
 \mathcal K^U=
 \begin{pmatrix}
 A&B\\
 B&-A
 \end{pmatrix}.
\]
Thus $\|\mathcal K^U\|\lesssim_{K_0} 1$ and \eqref{nondegenerate-bilinear} follows by Cauchy-Schwarz.
\end{proof}

\section{Proof of Corollary \ref{dec-corollary} from Theorem \ref{mainthm}}\label{section-decoupling-thm}

We now show that the Fourier support assumption
\eqref{cap} allows us to reduce the proof of
Corollary~\ref{dec-corollary} to families satisfying
the hypotheses of
Theorem~\ref{mainthm}.

\begin{proof}Write $\delta=R^{-1/2}$. Since the cap centres are distinct points of
$\delta\Z^2$, we can index the pieces by $n=\xi_\theta/\delta\in\Z^2$.
Write $f_n=f_\theta$. As usual, replace the characteristic function of the ball with a smooth function, so that we preserve the compact Fourier support:  choose a Schwartz function
$\psi$ with compact Fourier support and $|\psi|\ge1$ on the unit ball.
Set $\psi_R(x)=\psi(R^{-1}(x-x_0))$ and $H_n=\psi_R f_n$. A convolution with $\widehat\psi_R$, supported in $B(0,C\delta^2)$,
enlarges the support in \eqref{cap} by at most $C\delta^2$.
Since $q$ is Lipschitz on the bounded frequency region under consideration,
we may enlarge $C_0$ once, independently of $R$, so that $C_0\geq 1$ and
\eqref{cap} also holds for $H_n$ with centre $\delta n$.
Now, since $|\psi_R|^4\lesssim w_{B_R}$,
\begin{equation}\label{local}
 \Big\|\sum_n f_n\Big\|_{L^4(B_R)}
 \le \Big\|\sum_n H_n\Big\|_4,\qquad
 a_n:=\|H_n\|_4^2
 \lesssim\|f_n\|_{L^4(w_{B_R})}^2.
\end{equation}

Suppose $\langle H_{n_1}H_{n_3},H_{n_2}H_{n_4}\rangle\ne0$.
By Plancherel, the Fourier supports of the two products must intersect. Hence there exist $(\xi_i,\tau_i)\in\supp\widehat H_{n_i}$ with
\begin{align}\label{horizontal}
 \xi_1+\xi_3&=\xi_2+\xi_4,\\\label{vertical}
\tau_1+\tau_3&=\tau_2+\tau_4 .
\end{align}

By \eqref{horizontal} and the triangle inequality,
\[
|n_1-n_2+n_3-n_4|\leq \sum_{i=1}^4|\xi_i/\delta-n_{i}|\leq 4C_0.
\]
In order to apply Theorem~\ref{mainthm}, we need $|n_1-n_2+n_3-n_4|=0$. We want to increase the separation between the lattice points relative to the size of the caps. For this purpose we choose an integer $L>4C_0$, and partition the labels by
\[
 n\sim m\quad\Longleftrightarrow\quad n-m\in L\Z^2 .
\]

Within any one class, $(n_1-n_2)+(n_3-n_4)\in L\Z^2$.
Every nonzero vector of this lattice has length at least $L$, whereas
$|(n_1-n_2)+(n_3-n_4)|\le4 C_0<L$. Hence $n_1+n_3=n_2+n_4$. This proves the parallelogram condition for all interactions in the class.

It remains to check \eqref{angle-cond}. The identity \eqref{horizontal} gives a parallelogram with adjacent sides
$u=\xi_2-\xi_1$ and $v=\xi_4-\xi_1$. Since $\xi_3=\xi_1+u+v$,
expanding $q$ and then using \eqref{vertical} gives
\begin{equation}\label{eq:mixed-q}
| u\cdot v |=|q(\xi_1)-q(\xi_2)+q(\xi_3)-q(\xi_4)|\leq 4 C_0 \delta^2.
\end{equation}

For $U=n_2-n_1$ and $V=n_4-n_1$ we have
$|U-u/\delta|,|V-v/\delta|\le2 C_0$. Thus
\[
 |U\cdot V|\le4C_0+2C_0(|U|+|V|)+4C_0^2.
\]
If $\max\{|U|,|V|\}>0$, then $\max\{|U|,|V|\}\ge L>4C_0$ and hence
$|U\cdot V|\le6C_0\max\{|U|,|V|\}$. This proves that the angle condition holds. The case $\max\{|U|,|V|\}=0$ is immediate.

Each class has $1$-separated labels and satisfies the
parallelogram and angle conditions with $C_*=6C_0$.
Discarding the terms with $a_n=0$, for each nonempty
class $J$ set
\[
 T_J=\sum_{n\in J}a_n,\qquad
 p_n^J=\frac{a_n}{T_J},\qquad
 g_n=\frac{H_n}{\sqrt{a_n}}.
\]
Then $\|g_n\|_4=1$ and rescaling preserves admissibility.
Since $\#J\lesssim\delta^{-2}=R$, Theorem~\ref{mainthm}
and $\HH(p^J)\le\log\#J$ give
\[
 \Big\|\sum_{n\in J}H_n\Big\|_4^4
 \lesssim T_J^2(1+\HH(p^J))
 \lesssim T_J^2\log(1+R).
\]
Finally, since there are at most $L^2$ classes,
the triangle inequality, H\"older's inequality and
\eqref{local} yield
\begin{align*}
 \Big\|\sum_{\theta\in\Theta}f_\theta
 \Big\|_{L^4(B_R)}^4\lesssim\sum_J\Big\|\sum_{n\in J}H_n\Big\|_4^4
 &\lesssim\log(1+R)\sum_J T_J^2\\
 &\lesssim\log(1+R)
 \Big(\sum_{\theta\in\Theta}
 \|f_\theta\|_{L^4(w_{B_R})}^2\Big)^2.
\end{align*}
Taking fourth roots concludes the proof.
\end{proof}

\begin{rmk}A direct Fefferman--C\'ordoba argument \cite{F,C}
would use Plancherel and Cauchy--Schwarz to obtain
\[
 \left\|\sum_\theta f_\theta\right\|_4^4
 \leq M\sum_{\theta,\theta'}
 \|f_\theta f_{\theta'}\|_2^2
 \leq M\left(\sum_\theta\|f_\theta\|_4^2\right)^2,
\]
where $M$ is the maximum overlap multiplicity
of the cap sums $\theta+\theta'$. Such an estimate
would suffice for our purposes if
$M\lesssim\log(1+R)$.

However, writing $\delta=R^{-1/2}$ and fixing
$0<r<1$, we may choose, for sufficiently small
$\delta$, approximately $\delta^{-1}$ points
$\xi$ on a short arc of the circle $|\xi|=r$,
separated by more than $2C_0\delta$.
Since
\[
 (\xi,q(\xi))+(-\xi,q(-\xi))=(0,r^2),
\]
the corresponding distinct pairs of open caps
have sums containing a common neighbourhood
of $(0,r^2)$. Thus, the overlap multiplicity can be at least of order $\delta^{-1}=R^{1/2}$, which grows much faster than $\log(1+R)$.

The argument presented here circumvents this obstruction by grouping the parallelograms contributing to $\LL$ according to a common edge vector, completing squares to obtain nonnegative contributions, and controlling the remaining angular error.
\end{rmk}

\end{document}